\documentclass[12pt]{article}
\usepackage[T1]{fontenc}
\usepackage[utf8]{inputenc}
\usepackage[english]{babel}
\usepackage{amsmath,amssymb,amsthm,amsfonts,amscd,euscript,verbatim,newlfont}
\usepackage[left=2.5cm,right=2.2cm,top=2.5cm,bottom=3.5cm]{geometry}
\usepackage{hyperref}
\usepackage{comment}
\usepackage{tikz-cd}
\usepackage{tikz}
\usepackage{enumitem}
\usetikzlibrary{cd}
\usepackage[all]{xy}
\theoremstyle{definition}
\newtheorem{theorem}{Theorem}[section]
\newtheorem{lemma}[theorem]{Lemma}      
\newtheorem{deff}[theorem]{Definition}
\newtheorem{pr}[theorem]{Proposition}
\newtheorem{corollary}[theorem]{Corollary}
\newtheorem{rem}[theorem]{Remark}
\newtheorem{ex}[theorem]{Example}

\usepackage{sectsty}
\sectionfont{\bfseries}
\subsectionfont{\normalfont\textit}

\newcommand\al{\alpha}

\newcommand\lan{\langle}
\newcommand\ra{\rangle}

\newcommand\du{\underline{D}}

\newcommand\hrt{{\underline{Ht}}}

\newcommand\hw{{\underline{Hw}}}

\DeclareMathOperator\Ab{\operatorname{Ab}}
\DeclareMathOperator\Cone{\operatorname{Cone}}
\DeclareMathOperator\Mor{\operatorname{Mor}}
\DeclareMathOperator\Obj{\operatorname{Obj}}

\DeclareMathOperator\Kar{\operatorname{Kar}}
\DeclareMathOperator\Sum{\operatorname{Sum}}
\DeclareMathOperator\AddFunct{\operatorname{AddFunct}}
\DeclareMathOperator\Add{\operatorname{Add}}

\newcommand\perpp{{}^{\perp}}

\newcommand\obj{\operatorname{Obj}}

\newcommand{\modr}{\operatorname{Mod}\text{--}R}

\newcommand{\skipl}{\vspace{\baselineskip}}
\newcommand{\T}{\mathcal{T}}

\newcommand{\B}{\mathcal{B}}
\newcommand{\C}{\mathcal{C}}

\newcommand{\Fi}{\mathbb{F}}
\newcommand{\G}{\mathcal{G}}

\newcommand{\SA}{\Sigma\mathcal{A}}
\newcommand{\SkA}{\Sigma_{\kappa}\mathcal{A}}
\newcommand{\SHA}{\Sigma H^0\mathcal{A}}
\newcommand{\SkHA}{\Sigma_\kappa H^0\mathcal{A}}
\newcommand{\kantismall}{<$\kappa$-anti-small}
\newcommand{\Skanti}{$\Sigma_\kappa$-completion of a <$\kappa$-anti-small category}

\newcommand{\SF}{\Sigma F}
\newcommand{\SkF}{\Sigma_{\kappa}F}

\newcommand{\A}{\mathcal{A}}
\newcommand{\h}{^\wedge}
\newcommand{\Tl}{\T_{w\leq0}}
\newcommand{\Tg}{\T_{w\geq0}}

\usepackage{filecontents}

\usepackage[backend=biber, style=alphabetic]{biblatex}

\DeclareLabelalphaTemplate{
  \labelelement{
    \field[final]{shorthand}
    \field{label}
    \field[strwidth=3,strside=left,ifnames=1]{labelname}
    \field[strwidth=2,strside=left,
      names={1-1},ifnames=2,noalphaothers]{labelname}
    \field[strwidth=1,strside=left,
      ifnames={3-}]{labelname}
  }
  \labelelement{
    \field[strwidth=1,strside=left,
      names={2-2},ifnames=2,noalphaothers]{labelname}
  }
  \labelelement{
    \field[strwidth=2,strside=right]{year}
  }
}

\renewbibmacro{in:}{%
  \ifentrytype{article}
    {}
    {\printtext{\bibstring{in}\intitlepunct}}
}
\DeclareFieldFormat{titlecase}{%
  \ifcurrentfield{title}
    {\MakeSentenceCase*{#1}}
    {#1}%
}	
\usepackage{appendix}

\title{Universal coproduct completions of additive categories, and cardinal bounds for well-generated triangulated categories}
\author{Mikhail V. Bondarko, Roman V. Kuznetsov\thanks{The work  was supported by the RSF grant no. 26-11-00085.}}

\begin{document}
\maketitle
\begin{center}
  \begin{minipage}{0.8\linewidth}
    \begin{center}
        \textbf{Abstract}
    \end{center}

    We study certain universal coproduct completions as well as cardinal bounds for compactness and well-generation in triangulated categories.  Our starting point is the new  universal completion $\SkA$ of an additive category $\A$ under arbitrary coproducts that preserves the original $\A$-coproducts indexed by sets of cardinality $<\kappa$, where $\kappa$ is a regular cardinal.
    
    We give two applications of this construction. Firstly, for every uncountable regular cardinal  $\kappa$ we construct a nonzero small additive category $\A$ such that the homotopy category $K(\SkA)$ has no nonzero $\alpha$-compact objects for any regular $\alpha<\kappa$, whereas it is $\kappa$-well-generated. 
Secondly, we use our construction to study certain weight-exact localizations of derived categories of connective dg-categories. For every nonzero ring $R$ and every regular cardinal $\alpha$ this enables us to construct a well-generated triangulated category equipped with a smashing weight structure $w$ with heart equivalent to $\text{Proj-}R$ and a non-degenerate silting $t$-structure  adjacent to $w$, with the heart $\underline{Ht}$ equivalent to $\text{Mod-}R$. The object corresponding to the free module $R$ is compact in the heart of 
     this $w$, but is not $\alpha$-compact in the ambient triangulated category.


  \end{minipage}
\end{center}

\textbf{Key words and phrases:} well-generated triangulated categories; compact objects;
coproduct completion; additive localizations; weight structures; dg-categories; hearts of t-structures.

\textbf{2020 Mathematics Subject Classification:} 18G80, 18G35, 18E35, 18E05.
\tableofcontents
\newpage

\section{Introduction}

This paper introduces, for additive categories, a universal coproduct completion that preserves all coproducts of cardinality less than a prescribed regular cardinal. More precisely, let $\kappa$ be a regular
cardinal and let $\A$ be a locally small additive category admitting
coproducts indexed by sets of cardinality $<\kappa$. We construct a
fully faithful additive functor
\[
    \iota_{\kappa}:\A\longrightarrow\SkA
\]
into a locally small additive category with arbitrary small coproducts.
The functor $\iota_{\kappa}$ preserves coproducts of cardinality
$<\kappa$ and is universal among additive functors from $\A$ to
additive categories with small coproducts that preserve these
coproducts. Moreover, the objects of $\iota_{\kappa}(\A)$ are
$\kappa$-small, every object of $\SkA$ is a coproduct of such objects,
and the morphism sets admit an explicit description.

\skipl

We obtain this completion from the free additive coproduct completion $\SA$ by an additive localization. 
Our approach to additive localizations uses smashing weight structures: certain additive localizations preserving ($\kappa$-)coproducts are realized as restrictions of weight-exact Verdier localizations.
 We realize $\SkA$ as the image of $\SA$ under a weight-exact Verdier localization of $K(\SA)$.
The Karoubi closures of the images of the two classes defining the stupid weight structure on $K(\SA)$ form a smashing weight structure on the quotient.
The heart of this weight structure is the Karoubi envelope of $\SkA$.

\skipl

We give two applications of this construction.	 First, for every uncountable 
regular cardinal $\kappa$, we construct a nonzero small $\kappa$-coproduct-closed additive category $\A$ 
with the following property:  for every regular cardinal $\alpha<\kappa$ the zero functor is the only additive functor $\mathcal{G}:\mathcal{A}\to \Ab$ such that for every 
       family $a_i\in \mathcal{A}$, where $i\in I$ and  $|I|<\kappa$, the canonical homomorphism \[\varinjlim _{J\subset I, |J|<\alpha}\mathcal{G}(\coprod_{j\in J}a_j)\longrightarrow \mathcal{G}(\coprod_{i\in I} a_i)\] is  bijective. We say that such additive categories are \kantismall.  We give an example of a nonzero \kantismall \, category $\A$ by taking the opposite of 
       the subcategory of $\Fi$-Vect consisting of vector spaces that embed into 
        $\Fi^\alpha$ for some cardinal $\alpha<\kappa$;
         see Proposition \ref{lemma: ex of k ort}.
We then consider the homotopy category of complexes over its universal coproduct completion $\SkA$. This category is $\kappa$-well-generated, while the subcategory $K(\SkA)^\alpha$ of $\al$-compact objects is zero for every regular cardinal $\alpha<\kappa$. Consequently,  $K(\SkA)$ is not $\alpha$-well-generated for any
regular $\alpha<\kappa$. Hence $\kappa$ is the least regular cardinal for which $K(\SkA)$ is $\kappa$-well-generated. The only other result known to us that yields examples of this kind is Proposition 1.18 of \cite{efimov2026ktheory}. Our construction was obtained independently of Efimov's work, and it is somewhat simpler.

\skipl

The second application concerns compactness in the heart of a weight
structure. Fix a nonzero ring $R$. 
For every uncountable regular cardinal $\kappa$, we construct a weight-exact localization $D(\A)\to \T'$, where $\A$ is a small connective dg-category.
The smashing weight structure on $D(\A)$ descends to a smashing weight structure on $\T'$, whose heart is equivalent to  $\text{Proj-}R$.
The object corresponding to the free module $R$ is therefore compact as an object of the heart $\hw'$ and $\kappa$-compact in the ambient triangulated category.
By a suitable choice of the dg-category, we ensure that it is not $\alpha$-compact there for any regular $\alpha<\kappa$. Thus, even
when the heart remains equivalent to the same category of projective
modules, the ambient compactness cardinal of the corresponding
object can be arbitrarily large. We are not aware of any other examples of this kind.

\skipl

The paper is organized as follows. Section
\ref{section: preliminaries} recalls the necessary facts about
smallness, compactness, well-generated categories, and weight
structures. Section \ref{section: changing copr} studies universal
modifications of coproduct diagrams via additive localizations preserving coproducts. Section \ref{section: coproduct complection} constructs $\SkA$ and
establishes its universal property and its description of
morphisms. Section \ref{section: bounding below} gives the construction of
examples with a prescribed least regular cardinal of
well-generation. Section \ref{section: dg} applies the construction of $\SkA$ to
connective dg-categories and hearts of weight structures.

\skipl

\rem All cardinals considered in this paper are infinite. 
All coproducts in this paper are small.

\section{Preliminaries}\label{section: preliminaries}
    In this section we recall some definitions and results that will be used freely in what follows.

    \subsection{Some categorical definitions and notation}\label{subsection: cat def}
        \begin{itemize}
	  \item Let $R$ be a ring with identity. We write $\text{Proj-}R$ for the category of projective right $R$-modules. For a cardinal $\kappa$, we write $\text{Proj}_\kappa\text{-}R$ for the full subcategory of $\text{Proj-}R$ consisting of those modules that can be generated by fewer than $\kappa$ elements.
            \item If $C$ is a locally small category and $x, y\in \Obj (C)$, then $C(x, y)$ denotes the set of $C$-morphisms from $x$ to $y$.
	\item Following \cite[\S6.2]{Krause2010}, we use the term \textit{$\kappa$-coproduct} for coproducts indexed by sets of cardinality strictly less than $\kappa$.
	  \item We say that an additive category $C$ is \textit{coproduct-closed} (resp. \textit{$\kappa$-coproduct-closed}) if it admits all small coproducts (resp. all $\kappa$-coproducts). For a class $\mathcal{P}\subset \Obj(C)$, we say that $\mathcal{P}$ is \textit{coproduct-closed} (resp. \textit{$\kappa$-coproduct-closed}) in $C$ if it is closed under coproducts (resp. $\kappa$-coproducts) in $C$. Whenever we say that a class $\mathcal{P}\subset \Obj(C)$ is coproduct-closed (resp. $\kappa$-coproduct-closed), we implicitly assume that $C$ is coproduct-closed (resp. $\kappa$-coproduct-closed).
            \item We call $x$ a \textit{retract} of $y$ if $id_x$ factors through $y$. 
            \item A class $D\subset \Obj(C)$ is \textit{Karoubi-closed} if it is closed under retracts in $C$. 
            We write $\Kar_C(D)$ for the full subcategory of  $C$ consisting of all retracts of objects of $D$; so, $\Kar_C(D)$ is Karoubi-closed in $C$.
            \item We say that \textit{idempotents split} in $C$ if every idempotent $e: x\to x$ admits a splitting, i.e. there exist an object $y$ and morphisms $i: y\to x$, $p: x\to y$ such that $p\circ i=id_{y}$ and $i\circ p=e$.
            \item The \textit{Karoubi envelope} $\Kar(C)$ (no lower index) of an additive category $C$ is the category of “formal images” of idempotents in $C$. So, its objects are the pairs $(x, e)$ for $x\in \Obj(C), e\in C(x, x): e^2=e$, and the morphisms are given by the formula:
            \[\Kar(C)((x, e), (x', e'))=\{f\in C(x, x')| \,\,e'\circ f=f\circ e=f\}.\]

            The correspondence $x\mapsto (x, id_x)$ (for $x\in \Obj(C)$) fully embeds $C$ into $\Kar(C)$.  Moreover, idempotents split in $\Kar(C)$.

            \item For a class of objects $D$ in an additive category  $C$, let $\Sum(D)$ denote the class of coproducts of objects of $D$; we write $\Sum_{\kappa}(D)$ for $\kappa$-coproducts of objects of $D$ (that is, coproducts indexed by sets of cardinality $<\kappa$). We also use the notation $\Add(D)$ for the class of direct summands of objects of $\Sum(D)$.
            \item For objects $x, y$ of an additive category $C$, we write $x\perp y$ if $C(x, y) = \{0\}$. For classes  $D, E \subset \Obj(C)$, we write $D \perp E$ if $x\perp y$ for all $x\in D, y\in E$. We put \[D\perpp=\{y \in \Obj(C): x\perp y\,\,\,\,\, \forall  x\in D\}, \,\,\,\,\,\, \perpp E=\{x \in \Obj(C): x\perp y\,\,\,\,\, \forall y\in E\}.\]
	\item For additive categories $\A$ and $\B$, we write $\AddFunct(\A, \B)$ for the category of additive functors from $\A$ to $\B$. 
We use the notation $\AddFunct_{\coprod}(\A, \B)$ (resp. $\AddFunct_{\coprod_\kappa}(\A, \B)$) for the full subcategory of  $\AddFunct(\A, \B)$ consisting of functors that preserve all coproducts (resp. all $\kappa$-coproducts) that exist in $\A$.
        \end{itemize}
    \subsection{On well-generated triangulated categories}\label{subsection: WG basics}
	We collect the definitions and basic facts about compact objects in triangulated categories that will be needed below. They are due to  A. Neeman and H. Krause; cf. Remark \ref{rwell} below.  

        \deff An object $x$ of an additive category $\B$ is \textit{$\kappa$-small} if every morphism \\$x\to \coprod_{i\in I}y_i$ factors through the canonical morphism $\coprod_{i\in J}y_i\to \coprod_{i\in I}y_i$ for some $J\subset I$ with $|J|<\kappa$.

        We denote the class of  $\kappa$-small objects of $\B$ by $\B^{(\kappa)}$. 
For a coproduct-closed additive category, we call its $\aleph_0$-small objects \textit{compact}.

	\lemma\label{ldefcomp} Let $\T$ be a coproduct-closed triangulated category, and let $\kappa$ be a regular cardinal. 
    
    Then there exists a unique maximal triangulated subcategory $\mathcal{P}$ of $\kappa$-small objects in $\T$ such that the following holds: every morphism $p \to \coprod_{i\in I} x_i$, with $p \in \mathcal{P}$, factors through \[\coprod_{i\in I} \varphi_i : \coprod_{i\in I} p_i \to \coprod_{i\in I} x_i\] for some $p_i \in \mathcal{P}$. We call the objects in $\mathcal{P}$ \textit{$\kappa$-compact} and write $\T^\kappa$ for the full subcategory of $\kappa$-compact objects. 

\proof 
See the text between Theorem A and Theorem B in \cite{Krause2001}; cf. Remark 3.3.6 of \cite{Neeman2001}.
 \qed

    \skipl

    \deff  Let $\T$ be a coproduct-closed triangulated category, let $\mathcal{P}\subset \Obj(\T)$, let $L\subset \T$ be a triangulated subcategory, and let $\kappa$ be a regular cardinal.
    \begin{itemize}
        \item The subcategory $L$ is called \textit{localizing} (resp. \textit{$\kappa$-localizing}) if it is closed under small coproducts (resp. $\kappa$-coproducts).
        \item We write $\lan\mathcal{P}\ra$ for the smallest localizing subcategory of $\T$ containing $\mathcal{P}$.
        Moreover, we will say that $\lan\mathcal{P}\ra$ is \textit{generated by $\mathcal{P}$}  (and this applies  in the case  $\lan\mathcal{P}\ra=\T$ as well).

        \item We write $\lan\mathcal{P}\ra^\kappa$ for the smallest $\kappa$-localizing subcategory of $\T$ containing $\mathcal{P}$.
        \item The category $\T$ is \textit{$\kappa$-well-generated} if there exists a \textbf{set} of objects $\mathcal{P}\subset \T^\kappa$ (see Lemma \ref{ldefcomp}) such that $\lan\mathcal{P}\ra=\T$. 
    \end{itemize}

    \skipl





	 We will often use the following simple and well-known statements.
	 
	  \lemma\label{lloc}
	   Let $\T$ be a coproduct-closed triangulated category.
	  
	 \begin{enumerate} 
	\item\label{illoc1}
 If $\T$ is generated by $\mathcal{P}$  and $\mathcal{P}$ is shift-stable, then $\mathcal{P}^\perp=
 \{0\}$.

\item\label{illoc2}  If $D$ is a localizing subcategory of $\T$ then the localization functor $\pi:\T\to \T/D$ respects coproducts.

\end{enumerate} 
\proof 
\ref{illoc1}. This is an immediate consequence of the fact that the class $\perpp E$ is closed with respect to $\T$-coproducts for any $E\subset \obj \T$;  cf. the proof of  \cite[Proposition 8.4.1]{Neeman2001}.

\ref{illoc2}. This is  Corollary 3.2.11 of \cite{Neeman2001}.\qed

	\skipl
  \rem\label{rwell}  Our definition of $\kappa$-compact objects follows  \cite{Krause2001}. Consequently, Theorem C of loc. cit. (along with Lemma \ref{lloc}(\ref{illoc1}))  implies that our definition of well generation is equivalent to the definition given in loc. cit. Moreover, Theorem A of loc. cit. says that the latter definition is equivalent to the original definition from \cite{Neeman2001}.

    \lemma\label{lemma: ort to loc} Let $x\in \Obj(\T)$ and let $L\subset \T$ be a triangulated subcategory.
    \begin{enumerate} 
	\item\label{lemma: ort to loc 1} If $x\perp L$, then $\T(x, -)\cong \T/L(x, -)$.
	\item\label{lemma: ort to loc 2} If $L\perp x$, then $\T(-, x)\cong \T/L(-, x)$.
    \item\label{lemma: ort to loc 3} Let $\mathcal{S}\subset \Mor(\T)$. If $\T(s[n],x)$ is an isomorphism for every $s\in \mathcal{S}$ and $n\in\mathbb{Z}$, then \[\T(-, x)\cong \T/\lan \Cone(\mathcal{S})\ra(-, x).\]
    \end{enumerate}

    \proof  Assertion \ref{lemma: ort to loc 2} is Lemma 4.8.1 of \cite{Krause2010}, and assertion \ref{lemma: ort to loc 1} is dual. Assertion \ref{lemma: ort to loc 3} follows immediately from assertion \ref{lemma: ort to loc 2}. \qed
    
    \skipl

    \lemma\label{lemma: WG basics} Let $\T$ be a locally small coproduct-closed triangulated category, let $\mathcal{P}\subset \T$, let $\kappa$ be a regular cardinal, and let $\B$ be an additive $\kappa$-coproduct-closed category.  Then:
    \begin{enumerate}
        \item\label{lemma: loc is union of loc_k} $\lan\mathcal{P}\ra=\cup_K \lan\mathcal{P}\ra^K$, where $K$ ranges over all regular cardinals.
        \item\label{lemma: small closed under copr} $\B^{(\kappa)}$ is closed under $\kappa$-coproducts.
        \item $\T^{\aleph_0}=\T^{(\aleph_0)}$. Thus, the $\aleph_0$-compact objects of $\T$ are precisely its compact objects. 
       \item\label{lemma: compact are localising} $\T^\kappa$ is a $\kappa$-localizing subcategory. 
        \item\label{lemma: clWg=>all are compacts} If $\lan\T^\kappa\ra=\T$, then for every regular $K\geq \kappa$,  \[\T^K=\lan\T^\kappa\ra^K,\,\,\,\,\,\,\,\,\T=\cup_K\T^K.\]
        \item\label{lemma: loc small and preserve comp} Suppose $\cup _K \T^K=\T$, and let $\mathcal{P}\subset \T^\kappa$. Then, for every regular $K\geq\kappa$, the objects of $\T^K$ remain $K$-compact after localization by $\lan\mathcal{P}\ra$. If $\mathcal{P}$ is a set, then $\T/\lan\mathcal{P}\ra$ is locally small. 
    \end{enumerate}

    \proof
    \begin{enumerate}[nosep]
        \item This is Example 3.2.8 of \cite{Neeman2001}. 
        \item Obvious. 
        \item This is Remark 4.2.6 of \cite{Neeman2001}.
        \item This is Lemma 4.2.5 of \cite{Neeman2001}.
        \item This follows from Lemma 4.4.5 of \cite{Neeman2001} and assertion \ref{lemma: loc is union of loc_k}. 
        \item This is Lemma 4.4.4 and Corollary 4.4.3 of \cite{Neeman2001}.\qed
    \end{enumerate}
    
	\skipl

    \pr\label{theorem: wellgen for complexes main} Let $\mathcal{B}$ be a locally small coproduct-closed additive category, let $P_0$ be a class of $\kappa$-small objects such that $\Add(P_0)=\mathcal{B}$, and let $\kappa$ be an uncountable regular cardinal. Then  $K(\mathcal{B})^{\kappa}$ consists precisely of the objects isomorphic in $K(\B)$ to complexes whose terms lie in $\Sum_{\kappa}(P_0)$. Moreover, \[K(\mathcal{B})=\lan K(\mathcal{B})^\kappa\ra.\]  In particular, if $P_0$ is a set, then $K(\mathcal{B})$ is $\kappa$-well-generated.

\proof This is Theorem 5.3 of \cite{BondarkoKuznetsov2026}. See also Proposition 4.9 of \cite{SaorinStovicek2011}. \qed 

 \skipl


    \subsection{Weight structures: basics}\label{subsection: weight structure basics}
        Next, we recall the basic notions concerning weight structures and their usefulness in localization
problems.

        \deff Two subclasses $\T_{w\leq0}, \Tg \subset \Obj(\T)$ form a \textit{weight structure} $w$ on a triangulated category $\T$ if:
        \begin{enumerate}
            \item $\Tl, \Tg$ are Karoubi-closed in $\T$(that is, contain all $\T$-retracts of their elements). 
            \item $\Tl\subset \Tl[1]$ and $\Tg[1]\subset \Tg$.
            \item $\Tl\perp \Tg[1]$.
            \item For any $x\in \T$ there exists a distinguished triangle \[Lx\to x\to Rx\to Lx[1]\] with $Lx\in \Tl$ and $Rx\in\Tg[1]$.
        \end{enumerate}

	We will also use the following terminology.

        \deff Let $w$ be a weight structure on $\T$, and let $\T'$ be a triangulated category. 
        \begin{enumerate}
            \item  The full subcategory \[\hw=\T_{w=0}:=\Tl\cap \Tg\] is called the \textit{heart }of $w$. 
            \item If $w'$ is a weight structure on $\T'$, an exact functor $F:\T\to\T'$ is \textit{weight-exact }if  \[F(\Tl)\subset \T'_{w'\leq 0},\,\,\,\,\,\,\,\,\,\,\, F(\Tg)\subset \T'_{w'\geq 0}.\]
            \item Let $D\subset\T$ be a triangulated subcategory, and let $\pi: \T\to \T/D$  be a Verdier localization. We say that $w$ \textit{descends to} $\T/D$ if the  Karoubi closures of $\pi(\Tl), \pi(\Tg)$ form a weight structure on $\T/D$. 
            \item We call $w$ \textit{smashing } (resp. \textit{$\kappa$-smashing}) if $\T$ is coproduct-closed (resp. $\kappa$-coproduct-closed) and $\Tg$ is $\T$-coproduct-closed (resp. closed under $\kappa$-coproducts in $\T$).
        \end{enumerate}

        \rem 
        \begin{enumerate}
            \item Weight structures were independently introduced in \cite{Pauksztello2008} (under the name co-t-structures) and in  \cite{Bondarko2010}.
            \item For every additive category $\B$ the homotopy category $K(\B)$ carries the following \textit{stupid} weight
structure $w^{st}$ (see Remark 1.2.3(1) of \cite{BoS18b}): the classes $K(\B)_{w^{st}\geq0}$ and $K(\B)_{w^{st}\leq0}$ consist of (cohomological) complexes homotopy equivalent
to complexes concentrated in degrees $\leq0$ and $\geq 0$ respectively. If $\B$ admits small coproducts, then $w^{st}$ is smashing.
        \end{enumerate}
        
        \skipl

         Let us recall some properties of weight structures.

        \pr\label{pr: next weight basics} Let $(\T, w)$ be a triangulated category endowed with a weight structure.

        \begin{enumerate}

            \item If $w$ is smashing, then $\hw$ is coproduct-closed in $\T$.  
            
            \item Let $\T'$ be endowed with a weight structure $w'$. A weight-exact functor $F: \T\to\T'$ induces an additive functor $F^{\hw}: \hw\to \hw'$.

            If $F$ preserves coproducts, then so does $F^\hw$. 

            \item\label{pr: loc heart is karoubi closure} Let $D\subset\T$ be a localizing subcategory, and suppose that the smashing weight structure $w$ descends to $\T/D$. Then the descended weight structure  $w^{\T/D}$ is smashing, and its
heart $\hw^{\T/D}$ is the Karoubi closure of $\pi(\hw)$ in $\T/D$.

            \item\label{pr: universial localisation for heart} Let $\mathcal{S}\subset \Mor(\hw)$, and suppose that $w$ is smashing and $\T/\lan \Cone(\mathcal{S})\ra$ is locally small. Then $w$ descends to $\T/\lan \Cone(\mathcal{S})\ra$, and the restricted functor $\pi^\hw: \hw\to \pi(\hw)$ is universal among additive functors that invert $\mathcal{S}$ and preserve  coproducts.
        \end{enumerate}

        \proof 

        \begin{enumerate}[nosep]
            \item This follows from Proposition 1.2.4(17) of \cite{BondarkoSosnilo2019}. 
            \item Obvious. 
            \item The descended weight structure is smashing by Proposition 3.1.1(3) of \cite{BondarkoSosnilo2019}, and the description
   of its heart follows from Proposition 3.1.1(2) of ibid. 
            \item The descent of $w$ follows from  Theorem 3.1.3(3ii) of \cite{BondarkoSosnilo2019}. The universal property follows from Theorem 3.2.2(1,3) of ibid. \qed 
        \end{enumerate}

\section{Additive localizations and coproduct modifications}\label{section: changing copr}
	This section has two aims. First, we verify the claim about additive localizations preserving coproducts stated in Remark 3.2.3(3) of \cite{BondarkoSosnilo2019}. This result will be used as a technical tool below. Second, we consider a fairly general universal problem of modifying coproducts. All results in this section follow directly from \cite{BondarkoSosnilo2019} and will be used in section  \ref{section: coproduct complection}.

    \skipl

    \subsection{Additive localizations preserving coproducts}\label{subsection: univ add loc}

	We begin with the following theorem.

        \theorem\label{theorem: weight univ on almost heart} Let $w$ be a (resp. $\kappa$-)smashing weight structure on $\T$, and let $\A\subset \underline{Hw}$ be a full (resp. $\kappa$-)coproduct-closed subcategory such that $\Kar_{\T}(\A)=\underline{Hw}$, and let $S\subset \Mor(\A)$. Put $ \du:=\langle \Cone(\mathcal{S})\rangle$ (resp. $\du:=\langle \Cone(\mathcal{S})\rangle^\kappa$), and suppose that $\T/\du$ is locally small. Let $\pi_\A$ be the restriction to $\A$ of the localization functor $\pi: \T\to \T/\du$. Then $\pi_\A$ is the universal additive localization that inverts $\mathcal{S}$ and preserves  (resp. $\kappa$-)coproducts. 
        
        More precisely, for every (resp. $\kappa$-)coproduct-closed additive category  $\B$, the composition with $\pi_\A$ embeds \[\AddFunct_{\coprod}(\pi_\A(\A), \B) \,\,\,\,\,\,\,\,(\text{resp. } \AddFunct_{\coprod_\kappa}(\pi_\A(\A), \B) )\] into \[\AddFunct_{\coprod}(\A, \B) \,\,\,\,\,\,\,\ (\text{resp. } \AddFunct_{\coprod_\kappa}(\A, \B))\] as the full subcategory consisting of functors that invert $\mathcal{S}$.
        
        \proof  By Theorem 3.2.2 (1,3) of \cite{BondarkoSosnilo2019}, the assertion holds when $\A=\hw$. 

        Let $\A'$ be the image of $\A$ under $\pi$. Since $\Kar_\hw(\A)=\hw$, we have $\Kar_{\hw[\mathcal{S}^{-1}]}(\A')=\hw[\mathcal{S}^{-1}]$. We use the notation in the following commutative diagram: \[
\xymatrix@C=3em@R=3em{
    \A\ar@{^{(}->}[r]^{i} \ar[d]^{\pi_\A} \ar@/_2.5pc/ [dd]_{F} & \hw \ar[d]^{\pi_\hw} \\
     \A' \ar@{^{(}->}[r]^{i'} \ar@{-->}[d]^{G} & \hw[\mathcal{S}^{-1}]\\
    \B \ar@{^{(}->}[r]^{j} & \Kar(\B)
}
.\]

        First, we prove the "existence" part of the universal property of $\pi_\A$. Let $F$ be an additive coproduct-preserving functor from $\A$ to a coproduct-closed additive category $\B$ that inverts all morphisms of $\mathcal{S}$. Since idempotents split in $\Kar(\B)$, there exists a coproduct-preserving functor $\bar F: \hw\to \Kar(\B)$ such that \[\bar F\circ i=j\circ F.\]

        Moreover, $\bar F$ inverts all morphisms in $\mathcal{S}$; hence it factorizes as $\bar G\circ \pi_\hw$. The image of $\bar G \circ i'$ lies in the image of $j$, so there exists a functor $G:\A'\to \B$ such that \[j\circ G=\bar G\circ i'.\] Thus, we get \[j\circ G\circ \pi_\A=\bar G\circ i'\circ \pi_\A=\bar G \circ \pi_\hw \circ i=\bar F\circ i=j\circ F.\] Since $j$ is fully faithful, we get the required factorization \[G\circ\pi_\A=F.\]

        \skipl

        Next, we will prove the "full faithfulness" part. Clearly, natural transformations between functors in $\AddFunct_{\coprod}(\A',\B)$ yield natural transformations in $\AddFunct_{\coprod}(\A,\B)$. Moreover, since $\pi_\A$ is a bijection on objects, different transformations remain different. 

        Let $\Phi:F_1\Rightarrow F_2$ be a natural transformation between functors in $\AddFunct_{\coprod}(\A,\B)$ that invert all morphisms in $\mathcal{S}$. We define $\bar F_1, \bar F_2, \bar G_1, \bar G_2, G_1, G_2$ as in the "existence" part. Clearly, $\Phi$ yields a natural transformation $\bar\Phi: \bar F_1\Rightarrow \bar F_2$. Now the universal property of $\pi_\hw$ (see the beginning of this proof) gives us a natural transformation $\bar \Gamma: \bar G_1\Rightarrow \bar G_2$. Finally, $\bar\Gamma \bullet i':\bar G_1\circ i'\Rightarrow \bar G_2\circ i'$ is a natural transformation, and both images of $\bar G_1 \circ i'$ and $\bar G_2\circ i'$ are in the image of $j$. Therefore, each $\Phi:F_1\Rightarrow F_2$ induces the natural transformation $\Gamma: G_1\Rightarrow G_2$. 

        Thus, we have proved that \[\AddFunct_{\coprod}(\A', \B)\xrightarrow{-\circ \pi_\A} \AddFunct_{\coprod}(\A, \B)\]  is fully faithful and all functors that invert all morphisms in $\mathcal{S}$ are in the image. Obviously, only these functors occur in the form $-\circ \pi_\A$.
 
        The same proof applies to $\kappa$-coproducts. \qed

        \skipl

        \rem 
\begin{enumerate}
	\item Additive localizations and the weight-structural method for studying them were introduced in \cite{BondarkoSosnilo2018}. Additive localizations compatible with small coproducts were treated in  \cite{BondarkoSosnilo2019}. 
	\item Theorem \ref{theorem: weight univ on almost heart} is 
     a justification of 
     \cite[Remark 3.2.3(3)]{BondarkoSosnilo2019}.
\end{enumerate}

    \subsection{Universal modifications of coproducts}

    Throughout this subsection, we use the notation from the definition below.

    \deff\label{def: changing coproducts} Let $\T$  be a triangulated category with small coproducts, and let $\mathfrak{D}$ be a class of diagrams of the form $d=\{l_i: a_i\to b\,\,|\,\,i\in I\}$. For each diagram $d\in \mathfrak{D}$, let \[s_d=\sum_{i\in I}l_i:\coprod_{i\in I}a_i\to b\] be the morphism induced by the family $(l_i)_{i\in I}$.
  
    Let $\mathcal{S}$ be the class of all such morphisms. The localization \[\pi:\T\to \T/\lan \Cone(\mathcal{S})\ra\] is called the \textit{universal modification of coproducts associated with $\mathfrak{D}$}.

    \skipl

    \rem We do not assume that the above Verdier quotient is locally small.  In all applications considered below, however, it is locally small by Lemma \ref{lemma: preserving k comp during copr changing}.

    \lemma Let $F: \T\to C$ be an exact functor between triangulated categories. If $F$ preserves small coproducts and sends 
    each diagram $\{a_i\xrightarrow{l_i}b|\,\, i\in I\}$ in $\mathfrak{D}$ to a coproduct diagram, then $F$ factors uniquely through $\pi:\T\to \T/\lan \Cone(\mathcal{S})\ra$.

    \proof This is immediate from the definition of Verdier localization. \qed

    \lemma\label{lemma: unchanging subcategory D after changing coproducts} Let $D\subset\T$ be a full subcategory closed under shifts and containing all objects $a_i$ and $b$ appearing in the diagrams $d=\{a_i\xrightarrow{l_i}b|\,\, i\in I\}$ in $\mathfrak{D}$. Suppose that every diagram $d$ in $\mathfrak{D}$ is a coproduct diagram in $D$. Then the restriction of $\pi$ to $D$ is fully faithful. More generally, for
    every $x\in D$ there is a natural isomorphism \[\T(-, x)\cong \T/\lan \Cone(\mathcal{S})\ra(-, x).\]

    \proof By assumption, every diagram $d$ in $\mathfrak{D}$ is a coproduct diagram in $D$. Thus, for every $x\in D$, the natural morphism \[\T(b, x)\xrightarrow{-\circ(\sum_{i\in I}l_i)} \T(\coprod_{i\in I} a_i, x)\] is an isomorphism. Thus $\T(s, x)$ is an isomorphism for all  $s\in \mathcal{S}$ and $x\in D$. It remains to apply Lemma \ref{lemma: ort to loc}(\ref{lemma: ort to loc 3}). \qed

    \lemma\label{lemma: preserving k comp during copr changing} Suppose that $\T=\cup_K\T^K$, and let $\kappa$ be a regular cardinal. Assume that all objects $a_i$ and $b$ appearing in the diagrams in $\mathfrak{D}$ are $\kappa$-compact and that every indexing set $I$ has cardinality $<\kappa$. Then the localization $\pi: \T\to \T/\lan \Cone(\mathcal{S})\ra$ preserves $K$-compactness for every regular $K\geq\kappa$. If $\mathfrak{D}$ is a set, then the Verdier
    quotient $\T/\lan \Cone(\mathcal{S})\ra$ is locally small.
    \proof All objects in $\Cone(\mathcal{S})$ are $\kappa$-compact by Lemma \ref{lemma: WG basics}(\ref{lemma: compact are localising}). The 
     remaining statements are given by Lemma \ref{lemma: WG basics}(\ref{lemma: loc small and preserve comp}). \qed 

    \pr\label{pr: univ changing copr in almost heart} Let $w$ be a smashing weight structure on $\T$, and suppose that $\T=\cup_K\T^K$ (for example, this is the case if $\T$ is well-generated; see Lemma \ref{lemma: WG basics}(\ref{lemma: clWg=>all are compacts})).  Let $\B\subset\hw$ be a
    coproduct-closed full subcategory containing every $a_i$ and $b$ appearing in the diagrams in $\mathfrak{D}$, and suppose that $\Kar_{\T}(\B)=\hw$. Assume that $\mathfrak{D}$ is a set. Then the restriction of $\pi$ to $\B$ is the universal additive functor preserving  coproducts and turning every diagram in $\mathfrak{D}$ into a coproduct diagram. More precisely, for every coproduct-closed additive category $\mathcal{C}$, composition with $\pi$ induces an equivalence between $\AddFunct_{\coprod}(\pi(\B), \mathcal{C})$ and the full subcategory of $\AddFunct_{\coprod}(\B, \mathcal{C})$ consisting of functors that send every diagram in $\mathfrak{D}$ to a coproduct diagram.

    \proof Since $\mathfrak{D}$ is a set and $\T=\bigcup_K \T^K$, there exists a regular cardinal $\kappa$ such that all objects $a_i,b$ appearing in the diagrams in $\mathfrak{D}$ are $\kappa$-compact and all indexing sets have cardinality less than $\kappa$. By Lemma \ref{lemma: preserving k comp during copr changing}, the target of $\pi$ is locally small. Hence, Theorem \ref{theorem: weight univ on almost heart} applies. \qed

\section{Universal coproduct completions}\label{section: coproduct complection}

	We begin by recalling the free additive coproduct completion. 
    The relevant properties are collected in Lemma \ref{lemma: SA basics}. In subsection \ref{subsection: SkA} we modify the free completion so that $\kappa$-coproducts that already exist in the original category are preserved; for this purpose, we apply the results of the previous section. This construction will be used in sections \ref{section: bounding below} and \ref{section: dg}.

	\subsection{The free additive coproduct completion (a recollection)}\label{subsection: SA}


    \deff Let $\A$ be a preadditive category. Its \textit{free additive coproduct completion} $\SA$ is defined as follows. An object is a family $\{a_i\}_{i\in I}$ of objects of $\A$ indexed by an arbitrary set $I$. For two such families, morphisms are  $J\times I$ matrices whose $(j, i)$-entry lies in $\A(a_i, b_j)$ and for which every column has only finitely many nonzero entries. Composition is given by matrix multiplication. We write

     \[\iota: \A\to\SA,\,\,\,\,\,\,\,\,\,x\mapsto \{x\}\]

for the canonical embedding.


\skipl

    We next recall some simple properties of this construction:

    \lemma\label{lemma: SA basics} Let $\A$ be preadditive and let $\iota: \A\to\SA$ be its free additive coproduct completion.
    \begin{enumerate}
        \item $\SA$ is additive, and $\iota$ is additive.
        \item The family $\{a_i\}_{i\in I}$ with the evident maps is the coproduct of the objects $\iota(a_i)$. 
        \item\label{lemma: SA=Sum(A)} Every object of $\SA$ is a coproduct of objects in $\iota(\A)$.
        \item\label{lemma: i(A) are comact} The objects of $\iota(\A)$ are compact in $\SA$ (that is, are contained in the class $\SA^{(\aleph_0)}$). 
        \item\label{lemma: SA is universal} The functor $\iota: \A\to\SA$ is universal among additive functors from $\A$ to coproduct-closed additive categories. More precisely, for every such category $\B$, composition with $\iota$ induces an equivalence \[\AddFunct_{\coprod}(\Sigma\A, \B)\xrightarrow{\sim}\AddFunct(\A, \B).\]
        
        For an additive functor $F:\A\to\B$ we write $\SF$ for (a choice of a) coproduct-preserving functor such that $F=\SF\circ \iota$.
    \end{enumerate}
    \proof 
    Assertions 1-4 follow directly from the definition. Assertion \ref{lemma: SA is universal} is the universal property of the free additive coproduct completion; it follows from Theorem 5.35 of \cite{Kelly2005} applied to $\Ab$-enriched categories.
    \qed

    \subsection{The completion preserving \texorpdfstring{$\kappa$}{kappa}-coproducts}\label{subsection: SkA}
        We now define the universal coproduct completion compatible with the $\kappa$-coproducts in $\A$. Note that, since the objects of $\iota(\A)$ are compact in $\SA$, one usually has $\coprod_{i\in I}\iota(a_i)\not\cong\iota (\coprod_{i\in I}a_i)$.

        \pr\label{pr: SkA def} Let $\kappa$ be a regular cardinal, and let $\mathcal{A}$ be a small $\kappa$-coproduct-closed additive category.
        
        \begin{enumerate}
            \item\label{pr: SkA is universal} There exists a universal additive functor \[\iota_\kappa:\A\to \SkA\] into a coproduct-closed additive category such that $\iota_\kappa$ preserves every $\kappa$-coproduct. More precisely, for every such category $\B$, composition with $\iota_\kappa$ induces an equivalence \[\AddFunct_{\coprod}(\SkA, \B)\xrightarrow{\sim}\AddFunct_{\coprod_\kappa}(\A, \B).\]
            \item\label{pr: SkA is gen} Every object of $\SkA$ is a coproduct of objects in $\iota_\kappa(\A)$.
            \item\label{pr: SkA iso to Im} The functor $\iota_\kappa: \A\to \SkA$ is fully faithful. 
            \item\label{pr: SkA k small} The objects of $\iota_\kappa(\A)\subset\SkA$ are $\kappa$-small in $\SkA$.
            \item\label{pr: explicit structure of SkA} For arbitrary families $(a_i)_{i\in I}$ and $(b_j)_{j\in J}$ in $\A$, there is a natural isomorphism \[\SkA(\coprod_{i\in I}\iota_\kappa(a_i), \coprod_{j\in J}\iota_\kappa(b_j))\cong\prod_{i\in I}\varinjlim_{J_0\subset J, |J_0|<\kappa}\A(a_i, \coprod_{j\in J_0}b_j).\]
            \item\label{pr: SkA loc small} The category $\SkA$ is locally small. 
        \end{enumerate}

        \proof Consider the free completion $\iota:\mathcal{A}\to \SA$ and the homotopy category of complexes $K(\SA)$.  We define $\bar\pi$ to be the universal functor constructed in Proposition \ref{pr: univ changing copr in almost heart} for the diagrams \[\iota(a_i)\to\iota (\coprod_{i\in I}a_i),\,\,\,\,\,\text{for every family }  \{a_i\}_{i\in I}\in \Obj(\A)^I \text{ with } |I|<\kappa.\] By Proposition \ref{theorem: wellgen for complexes main}, $K(\SA)$ is $\aleph_1$-well-generated. Since $\A$ is small, the collection of such diagrams is a set. Furthermore, $\SA\subset \hw^{st} \text{ and } \Kar_{K(\SA)}(\SA)=\hw^{st}$. Thus, Proposition \ref{pr: univ changing copr in almost heart} is applicable with $\SA$ as $\B$. We now verify that $\SkA:=\bar\pi(\SA)$ and $ \iota_{\kappa}=\bar\pi\circ\iota$ have all the properties stated in the proposition.

        \begin{enumerate}
            \item By construction, $\iota_\kappa$ preserves $\kappa$-coproducts, by virtue of composition with $\bar\pi$. Its universal property follows from the universal properties of $\iota$ (see Lemma \ref{lemma: SA basics}(\ref{lemma: SA is universal})) and of $\bar\pi$ (see Proposition \ref{pr: univ changing copr in almost heart}).
            \item Since $\Sum(\iota(\A))=\SA$ by Lemma \ref{lemma: SA basics}(\ref{lemma: SA=Sum(A)}), and $\bar\pi$ is bijective on objects and preserves coproducts, every object of $\SkA$ is a coproduct of objects in $\iota_\kappa(\A)$.  
            \item The functor $\iota: \A\to\SA$ is fully faithful. Thus, the chosen diagrams \[\{\iota(a_i)\to \iota(\coprod_{i\in I}a_i)|i\in I\}\] are coproduct diagrams in $\iota(\A)[0]\subset K(\SA)$. Moreover, such diagrams are coproduct diagrams in the shift-closed (preadditive) subcategory \[D=\cup_{n\in \mathbb{Z}}\iota(\A)[n]\] since $\iota(\A)[0]\perp \cup_{n\neq 0}\iota(\A)[n]$.  Hence Lemma \ref{lemma: unchanging subcategory D after changing coproducts} implies that the localization is fully faithful on $D=\cup_{n\in \mathbb{Z}}\iota(\A)[n]$, so the composition $\iota_\kappa=\bar\pi\circ\iota$ is fully faithful too.
            \item Recall that by Proposition \ref{theorem: wellgen for complexes main}, $K(\SA)$ is $\aleph_1$-well-generated and the objects $\iota(\A)\subset K(\SA)$ are compact. Lemma \ref{lemma: preserving k comp during copr changing} shows that their images $\iota_\kappa(\A)$ are  $\max(\aleph_1, \kappa)$-compact in the quotient. Consequently, they are $\max(\aleph_1, \kappa)$-small in its full subcategory $\SkA$. This gives the assertion when $\kappa\geq \aleph_1$. For $\kappa=\aleph_0$, one has $\SkA=\SA$, and the objects $\iota(\A)$ are compact.  
            \item  Since a coproduct in the first argument of $\SkA(-,-)$ is sent to a product, it is enough to prove: \[\SkA(\iota_\kappa(a), \coprod_{j\in J}\iota_\kappa(b_j))\cong\varinjlim_{J_0\subset J, |J_0|<\kappa}\A(a, \coprod_{j\in J_0}b_j).\]

            By assertion \ref{pr: SkA k small}, $\iota_\kappa(a)$ is $\kappa$-small. Therefore \[
           \begin{aligned}
          \Sigma_\kappa\mathcal A\!\left(
             \iota_\kappa(a),
             \coprod_{j\in J}\iota_\kappa(b_j)
          \right)
          &\cong
          \mathop{\operatorname{\varinjlim}}_{\substack{J_0\subset J\\|J_0|<\kappa}}
          \Sigma_\kappa\mathcal A\!\left(
             \iota_\kappa(a),
             \coprod_{j\in J_0}\iota_\kappa(b_j)
          \right)\\
          &\cong
          \mathop{\operatorname{\varinjlim}}_{\substack{J_0\subset J\\|J_0|<\kappa}}
          \Sigma_\kappa\mathcal A\!\left(
             \iota_\kappa(a),
             \iota_\kappa\!\left(\coprod_{j\in J_0}b_j\right)
          \right)\\
          &\cong
          \mathop{\operatorname{\varinjlim}}_{\substack{J_0\subset J\\|J_0|<\kappa}}
          \mathcal A\!\left(a,\coprod_{j\in J_0}b_j\right).
          \end{aligned}
        \] The second isomorphism holds because $\iota_\kappa$ preserves $\kappa$-coproducts, and the third one follows from assertion \ref{pr: SkA iso to Im}.
        \item This follows immediately from assertion \ref{pr: explicit structure of SkA}.\qed
    \end{enumerate}

	\rem Although throughout this paper we use the universal coproduct completion compatible with $\kappa$-coproducts only for small categories $\A$, Proposition \ref{pr: SkA def} remains valid without this smallness assumption. 

Indeed, one may define the category $\SkA$ directly, taking its objects to be those of $\SA$ and its morphisms to be given by the formula in Proposition \ref{pr: SkA def}(\ref{pr: explicit structure of SkA}). All assertions of Proposition \ref{pr: SkA def} can be easily deduced from the corresponding assertions for small $\kappa$-coproduct-closed subcategories of $\A$, together with a direct verification from the definitions. 

Alternatively, one may pass to a larger universe to apply Theorem 3.2.2 of \cite{BondarkoSosnilo2019}. One then observes that, regardless of whether the corresponding localization is locally small, the subcategory $\SkA$ is locally small by the same argument as in the proof of assertion \ref{pr: explicit structure of SkA}.

        \lemma\label{lemma: funct univ} Let $\iota_\kappa:\A\to\SkA$ be the universal coproduct completion compatible with $\kappa$-coproducts, and let $\B$ be a coproduct-closed additive category. Let $F: \A\to\B$ be an additive functor preserving $\kappa$-coproducts, and let  $\SkF: \SkA\to \B$ be the coproduct-preserving functor determined by the universal property, so that $\SkF\circ \iota_\kappa=F$. Then:

        \begin{enumerate}
        	\item\label{lemma: funct univ inj} If $F$ is injective on morphisms, then $\SkF$ is injective on morphisms. 
        	\item\label{lemma: funct univ surj} If $F$ is surjective on morphisms and every object of $F(\A)$ is $\kappa$-small in $\B$, then $\SkF$ is
surjective on morphisms. 
        	\item\label{lemma: funct univ inj+surj} Consequently, if $F$ is fully faithful and every object of $F(\A)$ is $\kappa$-small in $\B$, then $\SkF$ is fully faithful. 
        \end{enumerate}
        
        \proof  
        \begin{enumerate} 
        	\item Since $\SkF$ is additive, it suffices to show that $\SkF(\varphi)=0\Rightarrow \varphi=0$. Since $\SkF$ preserves coproducts, we may assume that the morphism $\varphi: \iota_\kappa (a)\to \coprod_{j\in J} \iota_\kappa(b_j)$ has source in $\iota_\kappa(\A)$. By Proposition \ref{pr: SkA def}(\ref{pr: explicit structure of SkA}), $\varphi$ factors through a subcoproduct indexed by some $J_0\subset J$ with $|J_0|<\kappa$: \[\iota_\kappa(a)\xrightarrow{\iota_\kappa(\psi)}\coprod_{j\in J_0}\iota_\kappa(b_j)\hookrightarrow \coprod_{j\in J}\iota_\kappa(b_j).\] After applying $\SkF$, the last arrow is still a split monomorphism. Hence $\SkF(\varphi)=0$ implies $F(\psi)=0$, and therefore $\psi=0$ by injectivity of $F$ on morphisms.
        	\item Again it is enough to consider morphisms with source $F(a)$. Since $F(a)$ is $\kappa$-small, \[
  \begin{aligned}
  \mathcal B\!\left(F(a),\Sigma_\kappa F\!\left(
     \coprod_{j\in J}\iota_\kappa(b_j)
  \right)\right)
  &\cong
  \mathcal B\!\left(F(a),\coprod_{j\in J}F(b_j)\right)\\
  &\cong
  \mathop{\operatorname{\varinjlim}}_{\substack{J_0\subset J\\|J_0|<\kappa}}
  \mathcal B\!\left(F(a),\coprod_{j\in J_0}F(b_j)\right)\\
  &\cong
  \mathop{\operatorname{\varinjlim}}_{\substack{J_0\subset J\\|J_0|<\kappa}}
  \mathcal B\!\left(F(a),F\!\left(\coprod_{j\in J_0}b_j\right)\right).
  \end{aligned}
  \] Surjectivity of \(F\) on morphisms now gives the claim.
        	\item This is immediate from assertions \ref{lemma: funct univ inj} and \ref{lemma: funct univ surj}. \qed 
        \end{enumerate}

       \skipl
        
        \corollary\label{corollary: A k small calculation of SkA} 
\begin{enumerate}
	\item\label{corollary: A k small calculation of SkA uncountable k} Let $\A\subset \B^{(\kappa)}$ be a full additive subcategory of a coproduct-closed additive category $\B$, and assume that $\A$ is  $\kappa$-coproduct-closed. Then the natural functor $\SkA\to \B$ is an equivalence from $\SkA$ onto the full subcategory $\Sum(\A)\subset \B$.
	\item\label{corollary: A k small calculation of SkA k=N} Let $\A\subset \B^{(\aleph_0)}$ be a subclass of compact objects of a coproduct-closed additive category $\B$. Then the natural functor $\SA\to \B$ is an equivalence from $\SA$ onto the full subcategory $\Sum(\A)\subset \B$.
\end{enumerate}
\proof 
\begin{enumerate}
	\item This follows immediately from Lemma \ref{lemma: funct univ}(\ref{lemma: funct univ inj+surj}).
	\item This follows from assertion \ref{corollary: A k small calculation of SkA uncountable k} for $\Sum_{\aleph_0}(\A)$.\qed
\end{enumerate}

\skipl
        
        \ex\label{ex: SkA of proj k} Let $\kappa$ be an uncountable regular cardinal. By Theorem 1 of \cite{Kaplansky1958}, every
projective right $R$-module is a coproduct of projective modules generated by fewer than $\kappa$ elements. Hence Corollary \ref{corollary: A k small calculation of SkA}(\ref{corollary: A k small calculation of SkA uncountable k}) gives \[\Sigma_\kappa (\text{Proj}_{\kappa}\text{-}R)\simeq \text{Proj-}R.\]

\section{Lower bounds for well-generatedness}\label{section: bounding below}
	In this section, we construct, for every uncountable regular cardinal $\kappa$, a $\kappa$-well-generated triangulated category that is not $\alpha$-well-generated for any regular $\alpha<\kappa$. In particular, the least regular cardinal $\kappa$ for which a triangulated category is $\kappa$-well-generated can be arbitrarily large. 

\skipl

     \deff Let $\kappa$ be a regular cardinal, and let $\mathcal{B}$ be an additive $\kappa$-coproduct-closed category.
\begin{enumerate}
	\item For each regular cardinal $\alpha<\kappa$ we say that $\mathcal{B}$ is \textit{$\kappa$-orthogonal to $\alpha$-small objects} if the zero functor is the only additive functor $\mathcal{G}:\mathcal{B}\to \Ab$ with the following property: 

    \begin{enumerate}
        \item[($\star$)]\label{item:a ort char} For every 
       family $b_i\in \mathcal{B}$, where $i\in I$ and  $|I|<\kappa$, the canonical homomorphism \[\varinjlim _{J\subset I, |J|<\alpha}\mathcal{G}(\coprod_{j\in J}b_j)\longrightarrow \mathcal{G}(\coprod_{i\in I} b_i)\] is  bijective. 
    \end{enumerate}
	\item We say that $\mathcal{B}$ is <$\kappa$\textit{-anti-small } if it is $\kappa$-orthogonal to $\alpha$-small objects for every regular cardinal $\alpha<\kappa$.
\end{enumerate}

    \lemma\label{lemma:a ort is a ort} Let $\mathcal{B}$ be $\kappa$-orthogonal to $\alpha$-small objects, and suppose that $\mathcal{B} 
    \to\mathcal{T}$ is a full embedding that respects $\kappa$-coproducts and that $\mathcal{T}$ is a coproduct-closed triangulated category.

    \begin{enumerate}
        \item\label{lemma:a ort is a ort as subcategory} Then $\mathcal{T}^{(\alpha)}\perp \mathcal{B}$.
        \item\label{lemma:a ort is a ort not well gen} If $\mathcal{B}\neq 0$, then $\T$ is not $\alpha$-well-generated.
    \end{enumerate}
    
    \proof
    
    \begin{enumerate}

        \item   For every $G\in \mathcal{T}^{(\alpha)}$, the restricted functor $ Hom(G, -)|_{\mathcal{B}}$ satisfies the condition \hyperref[item:a ort char]{($\star$)} by $\alpha$-smallness. Since $\mathcal{B}$ is $\kappa$-orthogonal to $\alpha$-small objects, this restricted functor is zero. Thus $G\perp \mathcal{B}$.
        \item Assertion \ref{lemma:a ort is a ort as subcategory} gives \[0\neq \B\subset (\T^{(\alpha)})\perpp\subset (\T^\alpha)\perpp,\] since $\T^\alpha\subset \T^{(\alpha)}$. If $\T$ is $\alpha$-well-generated, then $(\T^\alpha)\perpp=(\lan \T^\alpha\ra)\perpp=\T\perpp=0$, a contradiction. \qed
    \end{enumerate}

    \skipl


    \skipl

	 We now construct a nonzero \kantismall\, additive category.

    \pr\label{lemma: ex of k ort} Let $\Fi$ be a field, let $\kappa$ be an uncountable regular cardinal, and let $\B$ be the full subcategory of $\Fi\text{-Vect}$ consisting of vector spaces that embed into a product $\prod_\alpha\Fi$ for some cardinal $\alpha<\kappa$. Then $\B^{op}$ is \kantismall. 

    \proof

	Clearly, $\B^{op}$ is $\kappa$-coproduct-closed, since coproducts in $\B^{op}$ correspond to products in $\B$. 

  	 Fix a regular $\alpha<\kappa$ and suppose, for a contradiction, that there is a nonzero additive functor $\G: \mathcal{B}^{op}\to \Ab$ satisfying condition \hyperref[item:a ort char]{($\star$)}  with cardinal $\alpha$. Since every subspace of a vector space is a direct summand, every object of $\B$ is a direct summand of a product $\prod_{\beta}\Fi$ with $\beta<\kappa$. Hence there is a cardinal $\beta$ with $\alpha\leq \beta<\kappa$ such that, for $X:=\prod_\beta\Fi$, we have $\G(X)\neq0$. Moreover, $\prod_{\beta}X\cong \prod_{\beta}\prod_{\beta}\Fi\cong\prod_{\beta\times\beta}\Fi$ belongs to $\B$, since $\beta\times\beta=\beta<\kappa$.

    The property \hyperref[item:a ort char]{($\star$)}  with cardinal $\alpha$ gives \[\G(\prod_\beta X)=\varinjlim_{A\subset\beta, |A|<\alpha}\G(\prod_A X).\] Since this direct limit is computed in $\Ab$, every element of $\G(\prod_\beta X)$ lies in the image of the morphism $\G(\prod_A X)\to \G(\prod_\beta X)$ for some suitable $A\subset \beta$; that is, every element of $\G(\prod_\beta X)$ is annihilated by the complementary morphism $\G(\prod_\beta X)\to \G(\prod_{\beta\setminus A} X)$. We construct an element for which no such $A$ exists. Let
$\varphi: \prod_{ \beta}X\to X$ be an $\Fi$-linear map whose restriction to the coproduct $\coprod_\beta X$ is the
sum of the maps $X\xrightarrow{id}X$ and which is extended arbitrarily to all of $ \prod_\beta X$.  Since $\G(X)\neq 0$, there exists a nonzero element $s\in \G(X)$. Fix such an $s$. The morphism $\varphi$ induces $\G(X)\xrightarrow{\G(\varphi)}\G(\prod_\beta X)$. We claim that $\G(\varphi)s\in \G(\prod_\beta X)$ is not annihilated by \[\G(\prod_\beta X)\to \G(\prod_{\beta\setminus A} X)\] for any $A\subset \beta$ with $|A|<\alpha$. Indeed, suppose it were annihilated. Then $s$ would lie in the kernel of the composite \[\G(X)\xrightarrow{\G(\varphi)}\G(\prod_\beta X)\to \G(\prod_{\beta\setminus A}X).\] Since $|A|<\alpha\leq \beta$, the complement $\beta\setminus A$ is nonempty. The composite in $\B$ \[\coprod_{\beta\setminus A}X\to \prod_\beta X\xrightarrow{\varphi}X\] is surjective, because the restriction of $\varphi$ to the direct sum is the summation map. Hence the composite $\prod_{(\beta\setminus A)}X\to \prod_{\beta}X\xrightarrow{\varphi}X$ is also surjective. Every surjective linear map splits, so after applying the additive functor $\G$, this composite becomes a split monomorphism. It is therefore injective, contradicting the fact that the nonzero element $s$ lies in its kernel.\qed

    	\skipl


	\rem 
	 Proposition \ref{lemma: ex of k ort} can be somewhat generalized. Recall that an abelian category $\A$  is said to satisfy the axiom $AB5\alpha$ if $\A$ admits small coproducts and $\alpha$-filtered colimits of exact sequences are exact.
	
	The same argument as in the proof of Proposition \ref{lemma: ex of k ort} shows that there is no nonzero additive functor $\mathcal{G}: \mathcal{B}^{op}\to\A$ satisfying \hyperref[item:a ort char]{($\star$)}  for a regular cardinal $\alpha<\kappa$, where $\A$ is an abelian category satisfying $AB5\alpha$.

Indeed, since $\A$ satisfies $AB5\alpha$, the sequence \[0 \longrightarrow \varinjlim _{A\subset\beta, |A|<\alpha}\mathcal{G}(\coprod_A X)\longrightarrow \mathcal{G}(\coprod_\beta X)\longrightarrow \varinjlim _{A\subset\beta, |A|<\alpha}\mathcal{G}(\coprod_{\beta\setminus A} X)\longrightarrow 0\] 

is short exact. The first morphism is an isomorphism by property \hyperref[item:a ort char]{($\star$)}; hence \[\varinjlim _{A\subset\beta, |A|<\alpha}\mathcal{G}(\coprod_{\beta\setminus A} X)\cong 0.\]

On the other hand, as in the proof of Proposition \ref{lemma: ex of k ort}, the composites \[\G(X)\xrightarrow{\G(\varphi)}\G(\coprod_\beta X)\to \G(\coprod_{\beta\setminus A}X)\] are split monomorphisms for every $A$ of cardinality $<\alpha$. 
By exactness of $\alpha$-filtered colimits, we obtain a monomorphism $\G(X)\hookrightarrow 0$, contrary to our choice of $X$.

This observation was motivated by \S6.9 of \cite{Krause2010}.

	\skipl

	\deff We say that a nonzero additive coproduct-closed category $\B$ is a $\Sigma_\kappa$\textit{-completion of a }<$\kappa$\textit{-anti-small category } if $\B$ is equivalent to a $\SkA$ for some small additive category $\A$ that is \kantismall.

	\skipl

    \pr\label{pr: small orthogonal subcategory in the coproduct-closed} For every uncountable regular cardinal $\kappa$, there exists a $\B$ that is a \Skanti. Moreover, if $\B\simeq \SkA$ for a \kantismall \, $\A$, then: 
	\begin{enumerate}
		\item The embedding $\A\to\B$ preserves $\kappa$-coproducts.
		\item $\A\subset \B^{(\kappa)}$.
		\item\label{pr: small orthogonal subcategory in the coproduct-closed: item Add(A)=B} $\Add(\A)=\B$ .
	\end{enumerate}
    \proof Let $\A$ be a nonzero small 
category that is \kantismall. For example, take $\A$ to be a small skeleton of the \kantismall\, category in Proposition \ref{lemma: ex of k ort}. 
 
    Let $\B$ be the category $\SkA$ constructed in Proposition \ref{pr: SkA def}. The assertions then follow from Proposition  \ref{pr: SkA def}(\ref{pr: SkA is universal})-(\ref{pr: SkA k small}). \qed

    \skipl

    \pr\label{pr: k is the minimal} Let $\kappa$ be an uncountable regular cardinal, and let $\B$  be a \Skanti. 
Then $K(\B)$ is $\kappa$-well-generated, whereas $K(\B)$ is not $\alpha$-well-generated for any regular cardinal $\alpha<\kappa$.

    \proof Let $\A$ be a \kantismall\, category such that $\B\simeq \SkA$. By Proposition \ref{pr: small orthogonal subcategory in the coproduct-closed}, $\A\subset \B^{(\kappa)}$ and $\Add(\A)=\B$. Proposition \ref{theorem: wellgen for complexes main} therefore implies that $K(\B)$ is $\kappa$-well-generated.

    On the other hand, $\A$ is \kantismall 
, and the composite inclusion $\A\subset\B \subset K(\B)$ preserves $\kappa$-coproducts. 
    Thus, Lemma \ref{lemma:a ort is a ort}(\ref{lemma:a ort is a ort not well gen}) now shows that $K(\B)$ is not $\alpha$-well-generated for any regular $\alpha<\kappa$.  \qed

    \skipl

    In fact, whenever $\A$ is a small 
additive category that is $\kappa$-orthogonal to $\alpha$-small objects, $K(\SkA)$ has no nonzero $\alpha$-compact objects. We will prove this in the remainder of this section.

    \lemma\label{lemma: right ort to compacts is smashing} Let $\T$ be a triangulated category with small coproducts, and let $\alpha$ be a regular cardinal. Then the subcategory $(\T^\alpha)\perpp$ is a localizing subcategory of $\T$ and is closed under products in $\T$. 

    \proof First, the subcategory $\T^\alpha$ of $\alpha$-compact objects  is triangulated by Lemma \ref{ldefcomp}. 
    Consequently, $(\T^\alpha)\perpp$ is a triangulated subcategory closed under products in $\T$. 
    Let $\varphi: p\to \coprod_{i\in I} x_i$ be a morphism from $p\in \T^\alpha$ to a coproduct of objects of $(\T^\alpha)\perpp$. By Lemma \ref{ldefcomp}, $\varphi$ factors as \[p\to \coprod_{i\in I}p_i\xrightarrow{\coprod_{i\in I}\varphi_i}\coprod_{i\in I}x_i\] with $p_i\in \T^\alpha$. Since $x_i\in (\T^\alpha)\perpp$, $\varphi_i=0$ for all $i$ in $I$. Thus, $\varphi=0$. Consequently, $(\T^\alpha)\perpp$ is a coproduct-closed subcategory as well. \qed

    \skipl
    
    \lemma\label{lemma: holimit in wellgen K(B)} Let $\B$ be a coproduct-closed additive category such that $K(\B)$ is well-generated. Then every object $x\in K(\B)$ is a homotopy limit of its stupid truncations $w^{st}_{\geq -n}x$ (see Definition 2.1 of \cite{Bokstedt1993} for the dual construction). 

    \proof First, since $K(\B)$ is well-generated, it has all small products by Corollary 1.18 of \cite{Neeman2001}; hence it makes sense to talk about homotopy limits. 
    
    Let $\C$ be the closure of $\B$ in $K(\B)$ under both coproducts and products, and let $F: K(\B)\to K(\C)$ be a functor induced by the embedding $\B\hookrightarrow\C$.
    The functor $F$ is exact and fully faithful, and it preserves coproducts. Therefore, by Proposition 1.21 of \cite{Neeman2001}, it admits a right adjoint $G$. 

    Since $\C$ is product-closed, $F(x)$ is the homotopy limit of $w^{st}_{\geq -n}F(x)$, see Example 4.2.2 of \cite{Krause2022}. $F$ preserves stupid truncations, so we obtain the distinguished  triangle 
    \[F(x)\to \prod_{n\in \mathbb{N}_0}F(w^{st}_{\geq -n}x)\xrightarrow{id-\Phi'}\prod_{n\in \mathbb{N}_0}F(w^{st}_{\geq -n}x)\to F(x)[1],\] where $\Phi'$ is the shifting map $\prod_{n\in \mathbb{N}_0}F(w^{st}_{\geq -n}x)\to \prod_{n\in \mathbb{N}_0}F(w^{st}_{\geq -n}x)$.
    
    The functor $G$ is exact by Lemma 5.3.6 of \cite{Neeman2001} and preserves products since it is a right adjoint. Hence  \[GF(x)\to \prod_{n\in \mathbb{N}_0}GF(w^{st}_{\geq -n}x)\xrightarrow{id-G\Phi'}\prod_{n\in \mathbb{N}_0}GF(w^{st}_{\geq -n}x)\to GF(x)[1]\] is a  distinguished triangle. The morphism $\Phi'$ has components $F(w^{st}_{\geq -n-1}x\to w^{st}_{\geq -n}x)$. Since $G$ preserves products,  $G\Phi'$ has components  $GF(w^{st}_{\geq -n-1}x\to w^{st}_{\geq -n}x)$.   
On the other hand, $F$ is fully faithful, so the unit $\eta: Id_{K(\B)}\Rightarrow G\circ F$ is an isomorphism by Theorem IV.3.1 of \cite{MacLane1998}. 
    Therefore, the diagram 
    \[x\to \prod_{n\in \mathbb{N}_0}w^{st}_{\geq -n}x\xrightarrow{id-\Phi}\prod_{n\in \mathbb{N}_0}w^{st}_{\geq -n}x\to x[1]\] is a distinguished  triangle, where $\Phi$ is the shift map. \qed 

    \skipl

    \lemma\label{lemma: K(B)=<B>^prod} Let $\B$ be a coproduct-closed additive category, and suppose that $K(\B)$ is well-generated. Then the only $\aleph_1$-localizing subcategory of $K(\B)$ that is closed under countable products and contains $\B$ is $K(\B)$ itself.

    \proof Every object of $K(\B)$ is an extension of an object from $K^{-}(\B)$ by an object in $K^{+}(\B)$. Next, every object in $K^{-}(\B)$ is a homotopy colimit of objects in $K^{b}(\B)$, see Example 4.2.2 of \cite{Krause2022}. On the other hand, every object in $K^{+}(\B)$ is a homotopy limit of objects in $K^{b}(\B)$ by Lemma \ref{lemma: holimit in wellgen K(B)}.  Finally, every object of $K^{b}(\B)$ is easily obtained by extensions and shifts of objects of $\B$ by induction. Thus, every object of $K(\B)$ can be constructed from objects of $\B$ via shifts, extensions, countable products and coproducts.  \qed

    \skipl

    \theorem\label{theorem: k-welgen} Let $\kappa$ be an uncountable regular cardinal, and let $\B$  be a \Skanti.  
Then $K(\B)$ is $\kappa$-well-generated and has no nonzero $\alpha$-compact objects for any regular cardinal $\alpha<\kappa$.

    \proof $K(\B)$ is $\kappa$-well-generated by Proposition \ref{pr: k is the minimal}. Fix a regular cardinal $\alpha<\kappa$, and choose a  \kantismall \,  category $\A$ such that $\B\simeq \SkA$. Then we have an inclusion $\A\subset (K(\B)^\alpha)\perpp$ by the proof of Proposition \ref{pr: k is the minimal} and Lemma \ref{lemma:a ort is a ort}(\ref{lemma:a ort is a ort as subcategory}). By Proposition \ref{pr: small orthogonal subcategory in the coproduct-closed}(\ref{pr: small orthogonal subcategory in the coproduct-closed: item Add(A)=B}) we have $\Add(\A)=\B$. By Lemma \ref{lemma: right ort to compacts is smashing}, $(K(\B)^\alpha)\perpp$ is a localizing subcategory of $K(\B)$  closed under products. Since $(K(\B)^\alpha)\perpp$ contains $\A$, it also contains $\B=\Add(\A)$. 
    Hence Lemma \ref{lemma: K(B)=<B>^prod} applies and we obtain $(K(\B)^\alpha)\perpp=K(\B)$. Thus, $K(\B)^\alpha=\{0\}$. \qed 

\rem Efimov also constructs examples of this kind in Proposition 1.18 of \cite{efimov2026ktheory}. We developed our construction independently of Efimov's work.

\section{Compactness in the heart \iffalse of a weight structure\fi versus compactness in the ambient category}\label{section: dg}
	In this section we apply the universal coproduct completion from section \ref{section: coproduct complection}. In particular, for each uncountable regular cardinal $\kappa$, Example \ref{ex: dg} constructs a $\kappa$-well-generated triangulated category whose smashing weight structure has a heart equivalent to $\text{Proj-}R$, whereas the object corresponding to $R$ is not $\beta$-compact in the ambient triangulated category for any regular $\beta<\kappa$; yet it is $\kappa$-compact. 

    \skipl

	
	Throughout this section, all dg-categories are over $\mathbb{Z}$. 

    \subsection{Preliminaries on dg-categories}

    We begin by recalling the dg-categorical notions and standard facts about derived categories that will be used below, following $\S\S$2--3 of  \cite{Keller2006}.
    
    \skipl
    
    \deff \begin{enumerate}
	\item A preadditive category $\A$ is a \textit{differential graded category}, or \textit{dg-category,} if every morphism space $\A(x, y)$ is a dg-$\mathbb{Z}$-module and composition is a morphism of  dg-$\mathbb{Z}$-modules $\A(y, z)\otimes_\mathbb{Z} \A(x, y)\to \A(x, z)$.
	\item Let $Z^0(\A)$ be the category with the same objects and morphism sets $Z^0(\A)(x, y)=Z^0(\A(x,y))$.
	\item Let $H^0(\A)$ be the category with the same objects and morphism sets $H^0(\A)(x, y)=H^0(\A(x, y))$.
\end{enumerate}

\skipl

    \ex Let $C_{dg}(\mathbb{Z})$ be the dg-category of complexes of abelian groups. Its morphism complexes are \[C_{dg}(\mathbb{Z})(L, M)^n=\prod_{i\in \mathbb{Z}}\Ab(L^i, M^{i+n})\] with differential $d(f)=d_M\circ f-(-1)^nf\circ d_L$.
    
    Then $Z^0(C_{dg}(\mathbb{Z}))=C(\Ab)$ and $H^0(C_{dg}(\mathbb{Z}))=K(\Ab)$.

\deff Let $\A$ and $\A'$ be small dg-categories.

\begin{enumerate}
	\item The \textit{opposite dg-category} $\A^{op}$ has the same objects and $\A^{op}(x, y)=\A(y, x).$ If $f\in\A^{op}(y, x)^p$ and $g\in\A^{op}(z, y)^q$, their composite in $\A^{op}$ is $(-1)^{pq}gf$.
	\item A functor $F:\A\to \A'$ is a \textit{dg-functor }if, for all $x, y\in\A$, the map $F(x, y): \A(x, y)\to \A'(Fx, Fy)$ is a morphism of dg-modules. The category $\mathcal{H}om(\A, \A')$ of dg-functors carries a natural dg-category structure; see $\S2.3$ of \cite{Keller2006}.
	\item Let $C_{dg}(\A)$ denote the \textit{dg-category of right dg $\A$-modules}, that is, dg-functors $\A^{op}\to C_{dg}(\mathbb{Z})$. To every $x\in\A$ we associate the \textit{representable module} $x\h:=\A(-, x)\in C_{dg}(\A)$. 
	\item The \textit{homotopy category }of right dg $\A$-modules is $\mathcal{H}(\A):=H^0(C_{dg}(\A))$. 
	\item For a dg $\A$-module $M$, its \textit{cohomology }is the graded functor $H^*(M): H^*(\A)^{op}\to \text{Grad}(\mathbb{Z})$, where $\text{Grad}(\mathbb{Z})$ denotes the graded category of $\mathbb{Z}$-graded abelian groups, whose  degree-$n$ morphisms shift degrees by $n$. 
The functor is given by $x\mapsto H^*(M(x))$. 
A morphism of dg $\A$-modules is a quasi-isomorphism if it induces an isomorphism on cohomology.
	\item The \textit{derived category }$D(\A)$ is the localization of $\mathcal{H}(\A)$ at quasi-isomorphisms. 
\end{enumerate}
    
    \lemma\label{lemma: dg basics} Let $\A$ be a  small dg-category.

    \begin{enumerate}
        \item\label{lemma: dg basics 6} For every $x\in\A, M\in D(\A)$, and $n\in \mathbb{Z}$,  \[D(\A)(x\h, M[n])\cong H^n(M(x)).\]
    	\item\label{lemma: dg basics 7} The Yoneda functor \[H^0\A\to D(\A),\,\,\,\,\,\,x\mapsto x\h\] is fully faithful and additive. 
        \item\label{lemma: dg basics 8} The category $D(\A)$ is a locally small coproduct-closed triangulated category, compactly generated by $\A\h$. 
    \end{enumerate}

    \proof See $\S\S3.2$ and $3.5$ of \cite{Keller2006}. \qed

    \skipl

    \deff A dg-category $\A$ is \textit{connective }if $H^n(\A(x, y))=0$ for all objects $x, y$ in $\A$ and all $n>0$. 
    
    \theorem\label{theorem: w on D(A)} Let $\A$ be a small connective dg-category, and let $D(\A)$ be its derived category. 
\begin{enumerate}
	\item $D(\A)$ carries a smashing weight structure $w$ such that all representable modules $x\h$ belong to the heart $\hw$.
	\item The canonical functor $\SHA\to \hw$ is fully faithful, and $\Kar_{D(\A)}(\SHA)=\hw$. 
\end{enumerate}
    \proof The first assertion follows from Theorem 3.2.3(2) of \cite{Bondarko2021}. 

		The functor $H^0\A\to \hw$ is fully faithful by Lemma \ref{lemma: dg basics}(\ref{lemma: dg basics 7}), and the images of its objects are compact in $D(\A)$ by Lemma \ref{lemma: dg basics}(\ref{lemma: dg basics 8}). Applying Corollary \ref{corollary: A k small calculation of SkA}(\ref{corollary: A k small calculation of SkA k=N}), we obtain that the natural functor $\SHA\to \hw$ is fully faithful. The equality $\Kar_{D(\A)}(\SHA)=\hw$ follows from 
Theorem 3.2.3(3) of \cite{Bondarko2021}. \qed   

    \subsection{A compact object in the heart \iffalse of the weight structure\fi with an arbitrarily large ambient compactness cardinal}
    
	Recall that, for a cardinal $\kappa$, $\text{Proj}_\kappa\text{-}R$ denotes the full subcategory of $\text{Proj-}R$ consisting of those modules that can be generated by fewer than $\kappa$ elements.

    \pr\label{pr: calculation of dg heart of D(A)} Let $\A$ be a small connective dg-category, and let $w$ be the smashing weight structure on $D(\A)$ (see Theorem \ref{theorem: w on D(A)}). Let $\kappa$ be a regular cardinal, and suppose that $\A$ is $\kappa$-coproduct-closed in the dg sense. Let $\T'=D(\A)/\lan \Cone(\mathcal{S})\ra$, where \[\mathcal{S}=\{\coprod_{i\in I} (x_i\h)\to (\coprod_{i\in I} x_i)\h|\,\,x_i\in \A,\, i\in I;\,|I|<\kappa\}.\] Denote the localization functor $D(\A)\to\T'$ by $\pi$.

    \begin{enumerate}
        \item\label{pr: calculation of dg heart of loc D(A)}  The localization $\pi$ respects coproducts and  $w$ descends to $D(\A)/\lan \Cone(\mathcal{S})\ra$; moreover, the descended weight structure $w'$ on $\T'$ is smashing. Furthermore, the natural functor $\SkHA\to \T'$ is fully faithful and (identifying $\SkHA$ with its essential image in $\T'$) we have $\hw'=\Kar_{\T'}(\SkHA)$.
        \item\label{pr: calculation of dg heart of D(A) Proj} In particular, if $H^0(\A)\simeq\text{Proj}_{\kappa}\text{-}R$ for an uncountable regular cardinal $\kappa$, then $\hw'\simeq \text{Proj-}R$.
        \item\label{pr: calculation of dg heart of D(A) iso of homs}  Let $x$ be an object of $\A$. Then $\pi (x\h)$ is $\kappa$-compact in $\T'$, and $\T'$ is $\kappa$-well-generated. Moreover, there is an isomorphism \[\T'(\pi x\h[n], \coprod_{j\in J}(\pi y_j\h))\cong H^{-n}\A(x, \coprod_{j\in J}y_j)\] for every $n\in \mathbb{Z}$ and every family $\{y_j\}_{j\in J}$ of objects of $\A$ with $|J|<\kappa$. 
        
        \item\label{pr: calculation of dg heart of D(A) not compact} Let $\beta<\kappa$ be a regular cardinal, let $x$ be an object of $\A$, and let $\{y_j\}_{j\in J}$ be a family  of objects of $\A$ with $|J|<\kappa$. Suppose that, for some $n\in\mathbb{Z}$, there exists a morphism $\varphi\in H^{-n}\A(x, \coprod_{j\in J}y_j)$ such that $\varphi$ does not factor through $\coprod_{j\in J_0}y_j$ for any subset $J_0\subset J$ with $|J_0|<\beta$.
         
         Then $\pi x\h$ is not $\beta$-small in $\T'$; consequently, it is not $\beta$-compact.
    \end{enumerate}
    
    \proof
    \begin{enumerate}
      
        \item By Lemma \ref{lloc}(\ref{illoc2}), $\pi$ respects coproducts. Since $D(\A)$ is compactly generated, $\T'$ is locally small by Lemma \ref{lemma: preserving k comp during copr changing}. 
       Next,  the weight structure $w$ descends to $\T'$ 
and the descended $w'$ is smashing by Proposition \ref{pr: next weight basics}(\ref{pr: loc heart is karoubi closure}, \ref{pr: universial localisation for heart}). 
The restriction of the localization functor $\pi: D(\A)\to \T'$ to $\SHA\subset \hw$ has the universal coproduct-modification property by Proposition \ref{pr: univ changing copr in almost heart}. 
By definition, $\Sigma_{\kappa}H^0(\A)$ has the same universal property. Hence Proposition \ref{pr: next weight basics}(\ref{pr: loc heart is karoubi closure}) identifies the heart of the quotient with the Karoubi closure of $\pi(\hw)$, whence $\hw'=\Kar_{\T'}(\pi(\Kar_{D(\A)}(\SHA)))=\Kar_{\T'}(\pi(\SHA))=\Kar_{\T'}(\SkHA)$.
        \item By Example \ref{ex: SkA of proj k}, $\SkHA$ is equivalent to $\text{Proj}\text{-}R$. Since idempotents split in $\text{Proj-}R$, $\Kar_{\T'}(\SkHA)\simeq \SkHA$. Therefore, by assertion \ref{pr: calculation of dg heart of loc D(A)}, \[\hw'=\Kar_{\T'}(\SkHA)\simeq \SkHA\simeq \text{Proj-}R.\] 
        \item The object $\pi(x\h)$ is $\kappa$-compact in $\T'$ by Lemma \ref{lemma: preserving k comp during copr changing}. $\T'$ is $\kappa$-well-generated because it is generated by objects $\pi(y\h)$ for $y\in \A$.
        
    Next,    Lemma \ref{lemma: unchanging subcategory D after changing coproducts} yields, for every $y\in \A$, a natural isomorphism $D(\A)(-, y\h)\cong\T'(\pi(-), \pi y\h)$. Indeed, with $D:=\cup_{n\in\mathbb{Z}}\A\h[n]$, the objects $(\coprod_{i\in I}a_i)\h$ remain coproducts in $D$, since the functors $D(\A)(-\h, y\h[n])\cong H^n(\A)(-, y)$ send coproducts to products. 
        
        Consequently, for every family $\{y_j\}_{j\in J}$ of objects of $\A$ with $|J|<\kappa$, we have \[\T'(\pi x\h[n], \coprod_{j\in J}(\pi y_j\h))\cong \T'(\pi x\h[n], \pi(\coprod_{j\in J}y_j)\h)\cong D(\A)(x\h[n], (\coprod_{j\in J}y_j)\h)\cong H^{-n}\A(x, \coprod_{j\in J}y_j).\] The first isomorphism holds because the two objects become isomorphic after localization: they are connected by one of the morphisms in $\mathcal{S}$, since $|J|<\kappa$. The second follows from the preceding observation, and the third from Lemma \ref{lemma: dg basics}(\ref{lemma: dg basics 6}). 
        \item This follows from assertion \ref{pr: calculation of dg heart of D(A) iso of homs}. \qed
    \end{enumerate}
   
    \skipl
    
    \ex\label{ex: dg} In the setting of Proposition \ref{pr: calculation of dg heart of D(A)}(\ref{pr: calculation of dg heart of D(A) Proj}), although $\pi R\h\in \hw'$ is compact as an object of the heart, it need not be $\alpha$-compact in the ambient category $\T'$ for any regular $\alpha<\kappa$. It is nevertheless $\kappa$-compact by Proposition \ref{pr: calculation of dg heart of D(A)}(\ref{pr: calculation of dg heart of D(A) iso of homs}). 
    
     By Proposition \ref{pr: calculation of dg heart of D(A)}(\ref{pr: calculation of dg heart of D(A) not compact}), it suffices to construct a dg-category such that, for every regular $\beta<\kappa$, there is a morphism in $H^{-1}\A(R, \coprod_{j\in \beta}R)$ that does not factor through any $\coprod_{j\in J}R$ with $|J|<\beta$.   

     \skipl
    
    One such dg-$\mathbb{Z}$-category $\A$ is defined as follows. Its objects are representatives of the isomorphism classes in $\text{Proj}_{\kappa}\text{-}R$, and its morphism complexes are concentrated in degrees $0$ and $-1$, with zero differentials. We put $\A^0(x, y)=\modr(x, y)$ and $\A^{-1}(x, y)=\modr(\coprod _{i\in \kappa}x, \coprod _{i\in \kappa}y)$ (where $\coprod _{i\in \kappa}x$ is just the coproduct of $\kappa$ copies of $x$). The composition of two morphisms of degree $-1$ is set equal to zero. The composition of morphisms of degrees $0$ and $-1$ is defined as follows: for every \[f\in\A^0(x, y)=\modr(x, y), \,\,\,\, g\in\A^{-1}(y, z)=\modr(\coprod _{i\in \kappa}y, \coprod _{i\in \kappa}z)\] we define \[g\circ f=\coprod_{i\in \kappa}x\xrightarrow{\coprod_{i\in \kappa}f}\coprod_{i\in \kappa} y\xrightarrow{g}\coprod_{i\in \kappa}z.\] Compositions of morphisms of degrees $0$ and $-1$ in the other order are defined analogously. In this example,  $H^{-1}\A=\A^{-1}$, and $R$ is not $\beta$-small with respect to $\A^{-1}$ for any regular $\beta<\kappa$. 
    Indeed, a bijection $\,\,\xi : \kappa\to\kappa\times \beta\,\,$ induces an isomorphism of free modules and hence an element of $\modr(\coprod _{i\in \kappa}R, \coprod_{i\in \kappa}\coprod_{j\in \beta}R)=\A^{-1}(R, \coprod _{j\in \beta}R)$. Because this map uses every basis component indexed by $\kappa\times \beta$, it does not factor through $\coprod_{j\in J}R$ for any proper subset $J\subsetneq \beta$, and in particular for no $J$ of cardinality $<\beta$. Hence $\pi(R\h)$ is not $\beta$-compact in $\T'$.

	\skipl

	 In fact,  if $\kappa$ is uncountable, then for any regular cardinal $\beta<\kappa$, the only $\beta$-compact object of $\hw'$ (viewed as an object of $\T'$) is zero. 

To see this, fix a regular cardinal $\beta<\kappa$. Let $P$ be a nonzero projective module that can be generated by fewer than $\kappa$ elements.  
Then $P$ is isomorphic to an object of $\A$, and the same argument as above shows that $\pi(P\h)$ is not $\beta$-compact in $\T'$. 

By Theorem 1 of \cite{Kaplansky1958}, every projective right $R$-module is a coproduct of projective modules generated by fewer than $\kappa$ elements. 
Moreover, the equivalence $\text{Proj-}R\simeq \hw'$ preserves coproducts. Hence every nonzero object in $\hw'$ is a coproduct of objects that are not $\beta$-compact in $\T'$.  

Since $\beta$-compact objects are closed under retracts, no nonzero  object of $\hw'$ is $\beta$-compact.

    \skipl

    \rem In the setting of Proposition \ref{pr: calculation of dg heart of D(A)}  there is a non-degenerate silting (see Definition 2.5 of \cite{Angeleri2017}) 
     $t$-structure $t'$ on $\T'=D(\A)/\lan \Cone(\mathcal{S})\ra$ that is left adjacent to the weight structure $w'$. 

    First, this weight structure $w'$ is smashing on the well-generated category $\T'$ by Proposition \ref{pr: calculation of dg heart of D(A)}(\ref{pr: calculation of dg heart of loc D(A)},\ref{pr: calculation of dg heart of D(A) iso of homs}). 
Since $\A\h$ generates $D(\A)$, its image $\pi(\A\h)$ generates $\T'$. Moreover, every object of $\pi(\A\h)$ belongs to the heart $\T'_{w'=0}$. Therefore, Corollary 2.3.1(1) of \cite{BondarkoSosnilo2019} implies that $w'$ is class-generated by $\pi(\A\h)$. 

    Let $M$ denote the coproduct $\coprod_{x\in \A}\pi(x\h)$. Since $\pi(\A\h)$ generates $w'$, we have \[\T'_{w'\geq 0}=(\bigcup_{i<0}\pi(\A\h)[i])^\perp=(\bigcup_{i<0}M[i])^\perp=M^{\perp_{>0}}.\] The weight structure $w'$ is smashing, so $M$ belongs to  $M^{\perp_{>0}}$ and the latter class is coproduct-closed. Thus, Remark 3.2 of \cite{Angeleri2020} 
    implies that $M$ is partial silting. 
    On the other hand, $M$ class-generates $w'$. In particular,
    $M$ generates $\T'$, and hence it is a silting object by Proposition 3.5 of ibid. That is, $(M^{\perp_{>0}}, M^{\perp_{\leq 0}})$ is a $t$-structure on $\T'$.

    $\T'$ is well-generated, so $t'=(M^{\perp_{>0}}, M^{\perp_{\leq 0}})$ is non-degenerate by Remark 3.6(2) of \cite{Angeleri2020}. 

\skipl

We can also describe the heart of $t'$ explicitly. By Theorem 3.2.3 of \cite{Bondarko2024}, $\hrt'$ is equivalent to $\AddFunct_{\coprod}(\hw', \Ab^{op})^{op}$. Since $\hw'=\Kar_{\T'}(\SkHA)$ by Proposition \ref{pr: calculation of dg heart of D(A)}(\ref{pr: calculation of dg heart of loc D(A)}), $\hrt'$ is equivalent to $\AddFunct_{\coprod}(\SkHA, \Ab^{op})^{op}$ by the universal property of Karoubian closure. Finally, $\AddFunct_{\coprod}(\SkHA, \Ab^{op})^{op}$ is equivalent to $\AddFunct_{\coprod_{\kappa}}(H^0\A, \Ab^{op})^{op}$ by the universal property of coproduct completion (Proposition \ref{pr: SkA def}(\ref{pr: SkA is universal})). Thus, $\hrt'$ is equivalent to $\AddFunct_{\prod_\kappa}((H^0\A)^{op}, \Ab)$. In the setting of Example \ref{ex: dg}, we have $H^0\A\simeq \text{Proj}_{\kappa}\text{-}R$, and hence $\hrt'$ is equivalent to $\modr$.

\printbibliography

\end{document}